\documentclass[11pt]{article}

\usepackage[margin=1in]{geometry}
\usepackage{amsmath,amsfonts,amsthm,amssymb}
\usepackage{bm}
\usepackage{cite}
\usepackage{mathrsfs}
\usepackage{hyperref}
\usepackage{float}
\usepackage{enumitem}
\usepackage{graphicx,fancyhdr}
\usepackage{mathrsfs,float}
\usepackage{multirow}
\usepackage{dsfont}
\usepackage{subfigure}
\usepackage{booktabs}
\usepackage{yfonts}
\usepackage{caption}
\usepackage{bbm}
\makeatletter

\numberwithin{equation}{section}
\newtheorem{theorem}{Theorem}[section]
\newtheorem{lemma}[theorem]{Lemma}
\newtheorem{proposition}[theorem]{Proposition}
\theoremstyle{definition}

\newtheorem{problem}[theorem]{Problem}

\theoremstyle{remark}
\newtheorem{remark}[theorem]{Remark}

\newcommand{\N}{\mathbb N}
\newcommand{\R}{\mathbb R}
\newcommand{\Om}{\Omega}
\newcommand{\norm}[1]{\left\lVert #1\right\rVert}
\newcommand{\dual}[2]{\left\langle #1,#2\right\rangle}
\newcommand{\dd}{\mathrm d}
\newcommand{\e}{\mathrm e}
\newcommand{\E}{\mathcal E}
\newcommand{\G}{\mathcal G}
\newcommand{\Dinf}{\mathcal D_{\infty}}

\DeclareMathOperator{\dist}{dist}
\DeclareMathOperator{\Ran}{Ran}

\begin{document}

\title{Sharp stability for the inverse $t$-source problem for\\
a space-fractional diffusion equation\\
by the single point observation}

\author{Zhiyuan Li \thanks{School of Mathematics and Statistics, Ningbo University, 818 Fenghua Road, Ningbo 315211, China. E-mail: lizhiyuan@nbu.edu.cn}
\and
Yikan Liu \thanks{Department of Mathematics, Kyoto University, Kitashirakawa-Oiwakecho, Sakyo-ku, Kyoto 606-8502, Japan. E-mail: liu.yikan.8z@kyoto-u.ac.jp}
\and
Kai Yu \thanks{School of Mathematics and Statistics, Ningbo University, 818 Fenghua Road, Ningbo 315211, China. E-mail: yukaimailbox@163.com}}
\date{}

\maketitle

\begin{abstract}
We study the inverse problem on determining the temporal component in the source term of a space-fractional diffusion equation by the observation data at a single interior point. Utilizing the heat kernel, we define the point observation and reduce the inverse problem to a Volterra equation of the first kind. The convolution structure yields the uniqueness under mild assumptions, whereas the compactness of the observation operator rules out unconditional $L^2$ stability. Bounding the unknown in $H^m$, we establish the conditional $L^2$ stability with a sharp H\"older exponent $m/(m+r)$, where $r$ is determined by the degree of degeneracy of the known spatial component at the observation point. Based on this estimate, we prove the corresponding convergence rate for the Tikhonov regularization with an $H^m$ penalty. Two-dimensional numerical experiments with two choices of source terms illustrate the reconstruction from noisy data in both nondegenerate and first-order degenerate cases.\medskip

\medskip

\end{abstract}


\section{Introduction}

\subsection{Model and motivation}

Let $\Om\subset\R^d$ be a bounded $C^{1,1}$ domain and $s\in(0,1)$, $T>0$ be constants. We consider the following initial value problem for a space-fractional diffusion equation with a homogeneous exterior condition:
\begin{equation}\label{eq:model}
\begin{cases}
\partial_tu(x,t)+(-\triangle)^s u(x,t)=f(x)p(t), & (x,t)\in\Om\times(0,T),\\
u(x,t)=0, & (x,t)\in(\R^d\setminus\overline\Om)\times(0,T),\\
u(x,0)=u_0(x), & x\in\Om.
\end{cases}
\end{equation}
Here the fractional Laplacian is defined by
\begin{equation}\label{eq:integral-fractional-laplacian-intro}
(-\triangle)^s v(x):=C_{d,s}\,\mathrm{p.v.}\int_{\R^d}\frac{v(x)-v(y)}{|x-y|^{d+2s}}\,\dd y,\quad x\in\Om,
\end{equation}
where \(C_{d,s}:=\frac{4^s\Gamma(d/2+s)}{\pi^{d/2}|\Gamma(-s)|}\); see \cite{LischkeEtAl2020} for details. Alternative definitions of the fractional Laplacian (such as the spectral fractional Laplacian) have also been used in literature (see e.g.\! \cite{BonitoPasciak2015,NochettoOtarolaSalgado2015}).

This article is concerned with the following inverse $t$-source problem.

\begin{problem}\label{prob-ISP}
Let the initial value $u_0$ and the spatial component $f$ of the source term in \eqref{eq:model} be given, and fix an interior point $x_0\in\Om$. Determine the temporal component $p$ of the source term by the single point observation
\begin{equation}\label{eq:observation}
m_p(t)=u(x_0,t;p),\quad 0<t<T.
\end{equation}
\end{problem}

The above problem for the model \eqref{eq:model} is motivated by the source identification in media whose transport is nonlocal in space but Markovian in time. Stable L\'evy flights provide a standard stochastic model for long jumps and heavy-tailed dispersion; physical and probabilistic background can be found in \cite{BucurValdinoci2016,MetzlerKlafter2000}. Measurements at a single interior point are relevant when a distributed sensor array is unavailable, as may occur in localized tracer monitoring and diffusion experiments with one embedded probe. The mathematical question is whether the time trace at one spatial location uniquely determines the temporal source factor and how the accuracy of its recovery depends on measurement noise.


\subsection{Related literature}

Inverse source problems for diffusion equations arise in applications such as identifying pollutant releases and reconstructing heat generation from concentration or temperature measurements. For diffusion equations, these problems have been studied extensively; see, for example, \cite{CannonEsteva1986,FarcasLesnic2006,YangFu2010}. The use of fractional diffusion models to describe temporal memory and spatially nonlocal transport has also motivated the study of inverse source problems for time-fractional equations \cite{ChengEtAl2009,SakamotoYamamoto2011}, space-fractional equations \cite{SalehiShayeganEtAl2019,YangFuLi2014}, and equations involving fractional operators in both time and space \cite{AlbarrakEtAl2026,LiWei2018}. A broader account of inverse problems for anomalous diffusion can be found in \cite{JinRundell2015}.

Of particular relevance here is the recovery of a temporal source factor from measurements at a single spatial point. For the heat equation, Saitoh, Tuan and Yamamoto \cite{SaitohTuanYamamoto2003} used reverse convolution inequalities to derive conditional stability estimates when the observation point lies outside the support of the known spatial profile, under suitable a priori bounds and restrictions on the number of sign changes of the temporal factor. For time-fractional diffusion equations, uniqueness from a single interior time trace was established in \cite{Liu2017,Liu2016}. Numerical reconstruction of a time-dependent source for a time-fractional diffusion equation was studied by Wei and Zhang \cite{WeiZhang2013}. Liu and Zhang \cite{LiuZhang2017} used a reverse convolution inequality to obtain multiple logarithmic stability when the sensor lies outside the support of the spatial source profile and proposed a fixed-point iteration for numerical reconstruction. For coupled subdiffusion systems, BenSalah and Liu \cite{BenSalahLiu2026} established Lipschitz stability for the temporal source from single-point measurements of all solution components via a series representation of the mild solution. They also proved uniqueness from a single solution component under an additional structural constraint, using a strict positivity property and a coupled Duhamel principle.

Temporal source recovery has also been investigated for diffusion equations with spatial fractional operators. Wen and Cheng \cite{WenCheng2018} developed a method of fundamental solutions combined with Tikhonov regularization for a space-fractional diffusion equation involving Riesz-Feller derivatives. Li and Wei \cite{LiWei2018} studied a time-space fractional diffusion equation with an interior point observation, establishing uniqueness and stability and developing a regularization method based on a Volterra integral equation. For a time-fractional diffusion-wave equation governed by the integral fractional Laplacian, Albarrak et al. \cite{AlbarrakEtAl2026} considered temporal source reconstruction from integral observations. Other studies address spatial source recovery: Yang, Fu, and Li \cite{YangFuLi2014} used generalized Tikhonov regularization and derived error estimates under a priori and a posteriori parameter choice rules, while Salehi Shayegan et al. \cite{SalehiShayeganEtAl2019} studied a variational formulation with final time data and obtained an adjoint representation of the derivative of the objective functional.

To formulate the point observation in \eqref{eq:observation}, one must also specify point values of the solution, which are not defined by an $L^2$-valued mild solution alone. Under the spatial regularity assumptions stated below, the symmetric heat kernel provides a pointwise realization of the mild solution that is continuous in the interior for every positive time. The required kernel estimates and semigroup facts follow from \cite{ChenKimSong2010,Davies1989}. Related interior and boundary regularity results for nonlocal parabolic equations are given in \cite{FelsingerKassmann2013,RosOtonVivas2018}. See \cite{CaffarelliSilvestre2007} for the whole-space extension of the fractional Laplacian and \cite{StingaTorrea2010,Stinga2019} for its semigroup counterpart. These results provide the analytical framework for defining the point observation and studying the inverse problem.


\subsection{Contributions and outline}

We first outline the mechanism behind the stability analysis. For two solutions with the same initial state, set $q=p_1-p_2$. Their difference at the sensor satisfies the Volterra equation of the first kind
\[
g(t):=u(x_0,t;p_1)-u(x_0,t;p_2)=\int_0^t K(t-\tau)q(\tau)\,\dd\tau,\quad K(t)=(S(t)f)(x_0),
\]
where $S(t)$ is the heat semigroup. If $f\in C(\overline\Om)$ and $f(x_0)\ne0$, then $K(t)\to f(x_0)$ as $t\to0$. Therefore the Titchmarsh convolution theorem (see \cite{GripenbergLondenStaffans1990,Titchmarsh1926}) yields uniqueness of the temporal factor in $L^1(0,T)$.

The main contributions of this work are summarized as follows.

\begin{enumerate}[label=\textup{(\roman*)},leftmargin=2em]
\item We formulate the point observation using the heat kernel of the fractional Laplacian with zero exterior condition and reduce the inverse problem to a scalar Volterra convolution equation. The observation operator is compact on $L^2(0,T)$, which rules out unconditional $L^2$ stability. Under the stated graph regularity assumptions, if the first nonzero generator trace of the known spatial profile at the sensor is of order $r-1$ for some integer $r\ge1$, we prove conditional $L^2$ stability on $H^m$-bounded sets with the sharp H\"older exponent $m/(m+r)$.
\item We derive the convergence rate $\delta^{m/(m+r)}$ for Tikhonov regularization with an $H^m$ penalty. Two-dimensional experiments with an $H^1$ penalty illustrate the reconstruction of two temporal sources, one smooth and one nonsmooth. We compare reconstructions from a nondegenerate sensor and a first-order degenerate sensor, including their errors and fitted convergence slopes. The observed deterioration in accuracy is consistent with the dependence of the theoretical exponent on the sensor degeneracy order.
\end{enumerate}

Section~\ref{sec:preliminaries} introduces the function spaces and the spatial operator. Section~\ref{sec:forward} establishes forward well-posedness, defines the point observation through the heat kernel, and derives the Volterra formulation and the required kernel regularity. Section~\ref{sec:stability} discusses uniqueness and the failure of unconditional $L^2$ stability, proves conditional stability for arbitrary finite degeneracy order, and establishes the sharpness of the exponent. Section~\ref{sec:numerics} presents Tikhonov regularization, proves its convergence rate, and reports the numerical experiments. Section~\ref{sec:discussion} concludes the paper.


\section{Preliminaries}\label{sec:preliminaries}

We first introduce the Sobolev spaces on the time interval and then specify the spatial operator. Throughout this article, we denote $A:=(-\triangle)^s$ as the fractional Laplacian with vanishing exterior condition.

For each integer $k\ge1$, define
\begin{equation}\label{eq:H0k-definition}
H_0^k(0,T):=\overline{C_c^\infty(0,T)}^{\,H^k(0,T)},\quad\norm\varphi_{H_0^k(0,T)}:=\|\varphi^{(k)}\|_{L^2(0,T)}.
\end{equation}
By the Poincar\'e inequality, the norm in \eqref{eq:H0k-definition} is equivalent to the usual $H^k(0,T)$ norm on $H_0^k(0,T)$. We define the negative Sobolev space by
\begin{equation}\label{eq:Hminus-k-definition}
H^{-k}(0,T):=(H_0^k(0,T))'
\end{equation}
with the dual norm
\[
\norm q_{H^{-k}(0,T)}=\sup_{\norm\varphi_{H_0^k(0,T)}\le1}|\dual q\varphi|.
\]
Besides, we use the standard Sobolev norm
\[
\|v\|_{H^m(0,T)}^2:=\sum_{j=0}^m\|v^{(j)}\|_{L^2(0,T)}^2,\quad m\in\N.
\]

We first prepare an interpolation inequality.

\begin{lemma}\label{lem:time-interpolation}
For integers $m,r\ge1,$ there exists a constant $C_{m,r}(T)>0$ such that
\begin{equation}\label{eq:preliminary-interpolation}
\|v\|_{L^2(0,T)}\le C_{m,r}(T)\|v\|_{H^{-r}(0,T)}^{m/(m+r)}\|v\|_{H^m(0,T)}^{r/(m+r)},\quad v\in H^m(0,T).
\end{equation}
\end{lemma}

\begin{proof}
The space $H^{-r}(0,T)$ defined in \eqref{eq:Hminus-k-definition} coincides, up to equivalent norms, with the restriction space of $H^{-r}(\R)$. Indeed, zero extension identifies $H_0^r(0,T)$ with a closed subspace of $H^r(\R)$, with equivalent norms. Therefore, the restriction maps $H^{-r}(\R)$ boundedly into $(H_0^r(0,T))'$, while the converse follows from the Hahn-Banach theorem applied to the zero-extended subspace. See also \cite{AdamsFournier2003,LionsMagenes1972}.

By the universal extension theorem of \cite{Rychkov1999}, there is a linear extension operator $E$ for the interval which is bounded both from $H^{-r}(0,T)$ to $H^{-r}(\R)$ and from $H^m(0,T)$ to $H^m(\R)$. Set $\theta=m/(m+r)$ so that $-r\theta+m(1-\theta)=0$. Then Plancherel's theorem and H\"older's inequality give
\begin{align*}
\|Ev\|_{L^2(\R)}^2 & =\int_\R\bigl((1+|\xi|^2)^{-r}|\widehat{Ev}(\xi)|^2\bigr)^\theta\bigl((1+|\xi|^2)^m|\widehat{Ev}(\xi)|^2\bigr)^{1-\theta}\,\dd\xi\\
& \le\|Ev\|_{H^{-r}(\R)}^{2\theta}\|Ev\|_{H^m(\R)}^{2(1-\theta)}.
\end{align*}
Taking square roots on both sides and using $(Ev)|_{(0,T)}=v$, we apply the bounds for $E$ at the two Sobolev orders to conclude \eqref{eq:preliminary-interpolation}.
\end{proof}

Next, we recall that the trace theorem in $(0,T)$ also gives the characterization
\[
H_0^k(0,T)=\{\varphi\in H^k(0,T):\varphi^{(j)}(0)=\varphi^{(j)}(T)=0,\ 0\le j\le k-1\}.
\]
Besides, for $q\in L^2(0,T)$ and an integer $k\ge1$, define the $k$-fold iterated integral by
\[
(J^k q)(t):=\frac1{(k-1)!}\int_0^t(t-\tau)^{k-1}q(\tau)\,\dd\tau.
\]
Then it is known that $J^k q\in H^k(0,T)$, $(J^k q)^{(k)}=q$, and $(J^k q)^{(j)}(0)=0$ for all integers $j=0,\dots,k-1$.

We next define the spatial operator for $0<s<1$. For a function $v$ defined in $\Om$, let $\widetilde v$ denote its zero extension to $\R^d$, and set
\[
\widetilde H^s(\Om):=\{v\in L^2(\Om):\widetilde v\in H^s(\R^d)\},\quad\norm v_{\widetilde H^s(\Om)}:=\norm{\widetilde v}_{H^s(\R^d)}.
\]
On this space, introduce the bilinear form
\[
\E(v,w):=\frac{C_{d,s}}2\int_{\R^d}\!\int_{\R^d}\frac{(\widetilde v(x)-\widetilde v(y))(\widetilde w(x)-\widetilde w(y))}{|x-y|^{d+2s}}\,\dd x\dd y.
\]
Then this bilinear form is densely defined, closed, and nonnegative in $L^2(\Om)$, and the fractional Poincar\'e inequality (see \cite{ServadeiValdinoci2013}) ensures its coercivity.
The associated self-adjoint operator $A$ is defined as
\[
D(A)=\{v\in\widetilde H^s(\Om):\exists\,g\in L^2(\Om)\mbox{ such that }\E(v,\varphi)=(g,\varphi)_{L^2(\Om)}\mbox{ for all }\varphi\in\widetilde H^s(\Om)\}
\]
with $A v:=g$. Thus $A$ is the $L^2$ realization of \eqref{eq:integral-fractional-laplacian-intro} with zero exterior condition. The fractional Poincar\'e inequality gives a constant $\lambda_1>0$ such that
\[
(A v,v)_{L^2(\Om)}=\E(v,v)\ge\lambda_1\norm v_{L^2(\Om)}^2,\quad v\in D(A).
\]
Moreover, the compact embedding $\widetilde H^s(\Om)\hookrightarrow L^2(\Om)$ implies that $A$ has compact resolvent. The relevant properties of fractional Sobolev spaces can be found in \cite{DiNezzaPalatucciValdinoci2012}.

Consequently, $S(t):=\e^{-t A}$ turns out to be a strongly continuous analytic contraction semigroup on $L^2(\Om)$, which is self-adjoint and positivity preserving. The Dirichlet form property further gives consistent contraction semigroups on $L^r(\Om)$ for $1\le r\le\infty$, which are strongly continuous for $1\le r<\infty$.

To deal with our inverse problem, we prepare the following classes of spatial profiles. For each integer $r\ge1$, define
\begin{equation}\label{eq:graph-class}
\Dinf^{(r)}:=\{v\in D(A^r)\cap C(\overline\Om):A^j v\in L^\infty(\Om),\ 1\le j\le r\},
\end{equation}
and write $\Dinf:=\Dinf^{(1)}$. The classes \(\Dinf^{(r)}\) are nonempty for every \(r\ge1\); see Proposition~\ref{prop:higher-profiles-exist}.


\section{Forward problem and point observation}\label{sec:forward}

\subsection{Forward problem}

We begin with the semigroup formulation of the forward problem and its heat kernel representation, which provides a pointwise interpretation of the mild solution. For $u_0,f\in L^2(\Om)$ and $p\in L^1(0,T)$, the mild solution is
\begin{equation}\label{eq:mild-solution}
u(t;p)=S(t)u_0+\int_0^tS(t-\tau)f\,p(\tau)\,\dd\tau.
\end{equation}
The semigroup $S(t)$ admits a positive symmetric Dirichlet heat kernel
\[
p_\Om:(0,\infty)\times\Om\times\Om\longrightarrow(0,\infty)
\]
such that
\[
(S(t)g)(x)=\int_\Om p_\Om(t,x,y)g(y)\,\dd y,\quad t>0.
\]
The existence, symmetry, positivity, and interior continuity of the Dirichlet heat kernel for the symmetric stable process on Lipschitz domains follow from \cite{BogdanGrzywnyRyznar2010}. The estimates in \cite{ChenKimSong2010} will be used for the interior diagonal bound and the boundary behavior of the heat kernel. The kernel satisfies the following identity
\begin{equation}\label{eq:chapman-kolmogorov}
\int_\Om p_\Om(t,x,z)p_\Om(r,z,y)\,\dd z=p_\Om(t+r,x,y).
\end{equation}
It is also dominated by the heat kernel of the symmetric $2s$-stable process on $\R^d$:
\begin{equation}\label{eq:kernel-domination}
0\le p_\Om(t,x,y)\le p_{\R^d}(t,x-y),
\end{equation}
and for any fixed interior point $x_0$, there holds
\begin{equation}\label{eq:survival-limit}
\int_\Om p_\Om(t,x_0,y)\,\dd y\longrightarrow1\quad(t\to0).
\end{equation}
The integral is the probability that a symmetric stable process starting at $x_0$ remains in $\Om$ up to time $t$. Since $x_0$ is an interior point, right continuity of the sample paths at zero gives \eqref{eq:survival-limit}.

We also record the interior diagonal estimate needed below. Choose a ball $B=B_\rho(x_0)$ with $\overline B\subset\Om$. Domain monotonicity of the transition kernels and \eqref{eq:kernel-domination} imply
\[
p_B(t,x_0,x_0)\le p_\Om(t,x_0,x_0)\le p_{\R^d}(t,0).
\]
Applying the two-sided estimate in \cite[Theorem~1.1(i)]{ChenKimSong2010} to $B$ and using the scaling of the heat kernel on $\R^d$, we obtain
\begin{equation}\label{eq:interior-diagonal-bound}
p_\Om(t,x_0,x_0)\asymp t^{-d/(2s)}\quad(t\to0).
\end{equation}

We collect the well-posedness of the forward problem as well as the continuity of the observation data with respect to the source term in the following theorem.

\begin{theorem}\label{thm:forward}
Let $u_0,f\in L^2(\Om)$ and $p\in L^1(0,T)$. Then \eqref{eq:mild-solution} defines the unique mild solution $u\in C([0,T];L^2(\Om))$ satisfying
\[
\norm{u(\,\cdot\,t;p)}_{L^2(\Om)}\le\norm{u_0}_{L^2(\Om)}+\norm f_{L^2(\Om)}\norm p_{L^1(0,t)},\quad0\le t\le T.
\]
If we further assume $u_0\in L^\infty(\Om)$ and $f\in C(\overline\Om),$ then the observation data \eqref{eq:observation} admits a pointwise representation for $0\le t\le T$ through the heat kernel as
\begin{equation}\label{eq:pointwise-mild}
u(x_0,t;p)=\int_\Om p_\Om(t,x_0,y)u_0(y)\,\dd y+\int_0^t\!\!\!\int_\Om p_\Om(t-\tau,x_0,y)f(y)p(\tau)\,\dd y\dd\tau.
\end{equation}
Moreover, for any $p_1,p_2\in L^1(0,T),$ there holds
\begin{equation}\label{eq:forward-Linfty}
\norm{u(\,\cdot\,,t;p_1)-u(\,\cdot\,,t;p_2)}_{L^\infty(\Om)}\le\norm f_{L^\infty(\Om)}\norm{p_1-p_2}_{L^1(0,t)},\quad0\le t\le T,
\end{equation}
and consequently
\[
\norm{u(x_0,\,\cdot\,;p_1)-u(x_0,\,\cdot\,;p_2)}_{L^\infty(0,T)}\le \norm f_{L^\infty(\Om)}\norm{p_1-p_2}_{L^1(0,T)}.
\]
\end{theorem}

\begin{proof}
For $u_0,f\in L^2(\Om)$ and $p\in L^1(0,T)$, the mild solution is given by \eqref{eq:mild-solution}. The stated $L^2$ estimate follows from the contraction of $S(t)$. Setting
\[
F(t):=\int_0^tS(t-\tau)f\,p(\tau)\,\dd\tau,
\]
we obtain $F\in C([0,T];L^2(\Om))$ from the strong continuity of $S(t)$ on $L^2(\Om)$ and the dominated convergence theorem. Together with the continuity of $S(t)u_0$, this proves the asserted time continuity. Meanwhile, the uniqueness follows from the mild solution formula \eqref{eq:mild-solution}.

Now it remains to justify \eqref{eq:pointwise-mild} and \eqref{eq:forward-Linfty} under the additional assumption $u_0\in L^\infty(\Om)$ and $f\in C(\overline\Om)$. The heat kernel expression in \eqref{eq:pointwise-mild} is well defined for every $0\le t\le T$. Since the positivity and the $L^\infty$-contraction of $S(t)$ give
$|(S(t)f)(x_0)|\le\norm f_{L^\infty(\Om)}$ for $t>0$, the second integral is absolutely convergent, and the observation data \eqref{eq:observation} is defined pointwise.

For the estimate \eqref{eq:forward-Linfty}, set $q=p_1-p_2$ and $w=u(\,\cdot\,;p_1)-u(\,\cdot\,;p_2)$. Then it is readily seen that
\[
w(\,\cdot\,,t)=\int_0^t S(t-\tau)f\,q(\tau)\,\dd\tau.
\]
Consider the heat kernel expression
\[
w^\sharp(x,t)=\int_0^t\!\!\!\int_\Om p_\Om(t-\tau,x,y)f(y)q(\tau)\,\dd y\dd\tau.
\]
Again, the positivity and the $L^\infty$-contraction of $S(t)$ imply
\[
\|w^\sharp(\,\cdot\,,t)\|_{L^\infty(\Om)}\le\norm f_{L^\infty(\Om)}\norm q_{L^1(0,t)}.
\]
To verify that $w^\sharp$ agrees in $L^2(\Om)$ with the difference of the mild solutions, let $\phi\in L^2(\Om)$. Symmetry and $L^2$ contraction give
\[
\int_\Om\!\int_\Om p_\Om(r,x,y)|f(y)||\phi(x)|\,\dd y\dd x=(|f|,S(r)|\phi|)_{L^2(\Om)}\le\norm f_{L^2(\Om)}\norm\phi_{L^2(\Om)}.
\]
Taking $r=t-\tau$, multiplying by $|q(\tau)|$, and integrating over $(0,t)$ justify the use of Fubini's theorem. It follows that $w^\sharp(\,\cdot\,,t)=w(\,\cdot\,,t)$ in $L^2(\Om)$. For each fixed $0<t\le T$, the function $w^\sharp(\,\cdot\,,t)$ is continuous in the interior: if $x_n\to x\in\Om$, then $(S(t-\tau)f)(x_n)\longrightarrow(S(t-\tau)f)(x)$ for $\tau<t$ as $n\to\infty$, while the integrand is bounded by $\|f\|_{L^\infty(\Om)}|q(\tau)|$. Therefore, the dominated convergence theorem gives the claimed spatial continuity. The same argument applies to the source contribution in \eqref{eq:pointwise-mild}, while $S(t)u_0$ is already continuous in the interior. This identifies the pointwise formula with the mild solution and proves \eqref{eq:forward-Linfty}. Evaluating this continuous function at $x_0$ gives the point observation estimate.
\end{proof}


\subsection{Point observation}

We now define the observation kernel and the Volterra operator associated with the point measurement \eqref{eq:observation}. Let $f\in C(\overline\Om)$ and introduce the observation kernel as
\begin{equation}\label{eq-def-K}
K(t):=(S(t)f)(x_0),\quad 0<t\le T.
\end{equation}
We also set $K(0)=f(x_0)$. By the positivity and $L^\infty$-contraction of $S(t)$, we have
\[
|K(t)|\le\|f\|_{L^\infty(\Om)},\quad 0<t\le T.
\]

We shall use the following two properties of point evaluation after applying the semigroup.

\begin{lemma}
\label{lem:point-evaluation}
For every $t>0$ and $h\in L^2(\Om),$ there holds
\[
|(S(t)h)(x_0)|\le p_\Om(2t,x_0,x_0)^{1/2}\norm h_{L^2(\Om)}.
\]
Thus $h\longmapsto(S(t)h)(x_0)$ is a bounded functional on $L^2(\Om)$.
\end{lemma}

\begin{proof}
The Cauchy-Schwarz inequality, symmetry, and \eqref{eq:chapman-kolmogorov} immediately yield
\[
|(S(t)h)(x_0)|\le\left(\int_\Om p_\Om(t,x_0,y)^2\,\dd y\right)^{1/2}\norm h_{L^2(\Om)}
=p_\Om(2t,x_0,x_0)^{1/2}\norm h_{L^2(\Om)}.
\]
Here we noticed that the value of the diagonal heat kernel is finite at every positive time.
\end{proof}

\begin{lemma}\label{lem:point-approximation}
Let $g\in C(\overline\Om)$. Then
\[
\lim_{t\to0}(S(t)g)(x_0)=g(x_0).
\]
\end{lemma}

\begin{proof}
The proof follows the standard approximate identity argument by splitting the heat kernel integral into a small neighborhood of $x_0$ and its complement. We also account for the total mass of the Dirichlet heat kernel, which is bounded by $1$ and converges to $1$ as $t\to0$ at the interior point $x_0$. For completeness, we give the details below.

Since $g\in C(\overline\Om)$, it is bounded and continuous at $x_0$. Set
\[
g_0:=g(x_0),\quad H_{x_0}(t):=\int_\Om p_\Om(t,x_0,y)\,\dd y.
\]
By \eqref{eq:survival-limit}, we know $H_{x_0}(t)\longrightarrow1$ as $t\to0$. Moreover, \eqref{eq:kernel-domination} and the unit mass of the heat kernel on $\R^d$ give $0\le H_{x_0}(t)\le1$ for every $t>0$.

Given $\varepsilon>0$, choose $0<r<\dist(x_0,\partial\Om)$ such that $|g(y)-g_0|<\varepsilon$ for $y\in B_r:=\{y\in\R^d:|y-x_0|<r\}$. Then it follows from the definition of $H_{x_0}(t)$ that
\begin{align*}
(S(t)g)(x_0)-g_0
&=\int_\Om p_\Om(t,x_0,y)\bigl(g(y)-g_0\bigr)\dd y
-g_0\bigl(1-H_{x_0}(t)\bigr)\\
&=I_1+I_2-g_0\bigl(1-H_{x_0}(t)\bigr),
\end{align*}
where
\[
I_1:=\int_{B_r}p_\Om(t,x_0,y)\bigl(g(y)-g_0\bigr)\dd y,\quad
I_2:=\int_{\Om\setminus B_r}p_\Om(t,x_0,y)\bigl(g(y)-g_0\bigr)\dd y.
\]
For $I_1$, we employ $|g(y)-g_0|<\varepsilon$ in $B_r$ and $p_\Om\ge0$ to estimate
\[
|I_1|\le\varepsilon\int_{B_r}p_\Om(t,x_0,y)\,\dd y\le\varepsilon H_{x_0}(t).
\]
For $I_2$, we apply the triangle inequality to obtain
\[
|I_2|\le(\norm g_{L^\infty(\Om)}+|g_0|)\int_{\Om\setminus B_r}p_\Om(t,x_0,y)\,\dd y.
\]
Combining these bounds yields
\[
|(S(t)g)(x_0)-g_0|
\le\varepsilon H_{x_0}(t)
+(\norm g_{L^\infty(\Om)}+|g_0|)
\int_{\Om\setminus B_r}p_\Om(t,x_0,y)\,\dd y
+|g_0||H_{x_0}(t)-1|.
\]

To estimate the contribution away from $x_0$, we utilize \eqref{eq:kernel-domination} and the scaling of the stable heat kernel to bound
\[
\int_{\Om\setminus B_r}p_\Om(t,x_0,y)\,\dd y
\le\int_{|z|\ge r}p_{\R^d}(t,z)\,\dd z
=\int_{|w|\ge r t^{-1/(2s)}}p_{\R^d}(1,w)\,\dd w
\longrightarrow0\quad(t\to0).
\]
Together with the fact that $H_{x_0}(t)\longrightarrow1$ as $t\to0$ and $0\le H_{x_0}(t)\le1$, we arrive at
\[
\limsup_{t\to0}|(S(t)g)(x_0)-g_0|\le\varepsilon.
\]
Passing $\varepsilon\to0$ completes the proof.
\end{proof}

The preceding two lemmas and the semigroup property imply that $K\in C[0,T]$ for every $f\in C(\overline\Om)$. In fact, the continuity at zero follows from Lemma~\ref{lem:point-approximation}. For $t_*>0$ and $|t-t_*|<t_*/2$, write
\[
K(t)=\bigl(S(t_*/4)S(t-t_*/4)f\bigr)(x_0).
\]
By Lemma~\ref{lem:point-evaluation}, the map $h\longmapsto(S(t_*/4)h)(x_0)$ is bounded on $L^2(\Om)$, while the strong continuity gives $S(t-t_*/4)f\longrightarrow S(3t_*/4)f$ in $L^2(\Om)$. Hence $K(t)\longrightarrow K(t_*)$ as $t\to t_*$, and the continuity claim follows.

For $p\in L^1(0,T)$, we subtract the contribution of the known initial value $u_0$ to define
\[
\mathcal N(p)(t):=u(x_0,t;p)-(S(t)u_0)(x_0)
\]
and the Volterra observation operator by
\begin{equation}\label{eq:global-observation-operator}
(\G p)(t):=\int_0^t K(t-\tau)p(\tau)\,\dd\tau.
\end{equation}
Now that $K\in C[0,T]\subset L^1(0,T)$, Young's inequality for convolutions implies that $\G$ is bounded on $L^2(0,T)$ with the estimate
\begin{equation}\label{eq:Gf-L2-bound}
\|\G p\|_{L^2(0,T)}\le\|K\|_{L^1(0,T)}\|p\|_{L^2(0,T)}\le T\|f\|_{L^\infty(\Om)}\|p\|_{L^2(0,T)}.
\end{equation}
The pointwise representation \eqref{eq:pointwise-mild} gives $\mathcal N(p)=\G p$ for every $p\in L^1(0,T)$. Moreover, with $\mathcal N(p)(0)=0$, the right-hand side of
\eqref{eq:global-observation-operator} belongs to $C[0,T]$, since $K\in C[0,T]$ and $p\in L^1(0,T)$ imply $K*p\in C[0,T]$. Consequently, for $q=p_1-p_2$, we have
\begin{equation}\label{eq:difference-Volterra}
u(x_0,t;p_1)-u(x_0,t;p_2)=(K*q)(t),\quad 0<t\le T.
\end{equation}
Identity \eqref{eq:difference-Volterra} does not depend on the common initial value, since the terms $S(t)u_0$ cancel. In particular, it remains valid for $u_0\in L^2(\Om)$: Lemma~\ref{lem:point-evaluation} defines $(S(t)u_0)(x_0)$ for every $t>0$, and the source contribution is well defined for $f\in C(\overline\Om)$. Thus, this identity does not require $u_0\in L^\infty(\Om)$.


\subsection{Kernel regularity}

In this subsection, we first relate the regularity of the observation kernel $K(t)$ defined in \eqref{eq-def-K} with that of the spatial component $f$ under powers of the generator $A$. The values of $(A^j f)(x_0)$ ($k=0,1,\dots$) determine the initial derivatives of $K$ and, in particular, its degree of vanishing at $t=0$, which will appear in the stability analysis below. 

\begin{lemma}\label{lem:kernel-regularity}
Let $r\ge1$ be an integer and $f\in\Dinf^{(r)}$. Assume that $A^j f$ is continuous at $x_0$ for $1\le j\le r-1$. Then the observation kernel $K$ defined by \eqref{eq-def-K} satisfies $K\in W^{r,\infty}(0,T),$ and
\begin{equation}\label{eq:kernel-derivatives}
K^{(j)}(t)=(-1)^j(S(t)A^j f)(x_0),\quad j=0,1,\dots,r,\ t>0.
\end{equation}
Moreover, we have
\begin{equation}\label{eq:kernel-traces}
K^{(j)}(0)=(-1)^j(A^j f)(x_0),\ j=0,\dots,r-1,\quad\|K^{(r)}\|_{L^\infty(0,T)}\le\|A^r f\|_{L^\infty(\Om)}.
\end{equation}
\end{lemma}

\begin{proof}
We first show the assertions for $r=1$. Fix $t>0$. For all sufficiently small $h$, the semigroup property gives
\[
\frac{S(t+h)f-S(t)f}h=S(t/2)\frac{S(t/2+h)f-S(t/2)f}h.
\]
Since $f\in D(A)$, the generator identity for the strongly continuous semigroup on $L^2(\Om)$ yields
\[
\frac{S(t/2+h)f-S(t/2)f}h\longrightarrow-AS(t/2)f=-S(t/2)Af\quad\mbox{in }L^2(\Om)\mbox{ as }h\to0.
\]
By Lemma~\ref{lem:point-evaluation}, the map $v\longmapsto(S(t/2)v)(x_0)$ is a bounded linear functional on $L^2(\Om)$. Applying it to the difference quotient yields
\[
K'(t)=-(S(t)Af)(x_0),\quad t>0.
\]
Since $A f\in L^\infty(\Om)$ and $S(t)$ is an $L^\infty$-contraction, we obtain
\begin{equation}\label{eq:K-bound}
|K'(t)|\le\norm{A f}_{L^\infty(\Om)},\quad t>0.
\end{equation}

It remains to justify absolute continuity up to $t=0$. Fix $t_0>0$ and put $\delta=t_0/2$. For $t$ sufficiently close to $t_0$, we have
\[
(S(t)A f)(x_0)=\bigl(S(\delta)S(t-\delta)A f\bigr)(x_0).
\]
Then the strong continuity on $L^2(\Om)$ and the boundedness of the map $f\longmapsto(S(\delta)f)(x_0)$ imply that $t\longmapsto(S(t)A f)(x_0)$ is continuous at $t_0$. Thus $K\in C^1([\varepsilon,T])$ for every $0<\varepsilon<T$. Hence, for $0<\varepsilon<t\le T$, we see
\[
K(t)-K(\varepsilon)=-\int_\varepsilon^t(S(\tau)A f)(x_0)\,\dd\tau.
\]
Therefore, Lemma~\ref{lem:point-approximation} indicates $K(\varepsilon)\longrightarrow f(x_0)=K(0)$ as $\varepsilon\to0$, while the integrand is bounded by $\norm{A f}_{L^\infty(\Om)}$. Then the dominated convergence theorem yields
\[
K(t)=K(0)-\int_0^t(S(\tau)Af)(x_0)\,\dd\tau.
\]
Consequently, $K$ is absolutely continuous on $[0,T]$. Together with the derivative formula and \eqref{eq:K-bound}, this proves the assertions for $r=1$. In this case, the only trace required at $t=0$ is $K(0)$.

We now iterate this argument. For each $j=0,\dots,r-1$, the function $g=A^j f$ satisfies $g\in D(A)$ and $g,A g\in L^\infty(\Om)$. By assumption, $g$ is continuous at $x_0$, so the preceding argument works for $g$ in place of $f$, which only requires the boundedness of $A g=A^{j+1}f$ rather than its continuity at $x_0$. Thus we conclude that
\[
t\longmapsto(S(t)A^j f)(x_0)
\]
is absolutely continuous on $[0,T]$, has derivative $-(S(t)A^{j+1}f)(x_0)$ for $t>0$, and converges to $(A^j f)(x_0)$ as $t\to0$. Starting with $j=0$ and iterating up to $j=r-1$ gives \eqref{eq:kernel-derivatives} and the trace identities in \eqref{eq:kernel-traces}. The final estimate in \eqref{eq:kernel-traces} follows from the $L^\infty$-contraction of $S(t)$ applied to $A^r f$.
\end{proof}


\section{H\"older stability}\label{sec:stability}

This section establishes conditional H\"older stability for Problem~\ref{prob-ISP}. We first discuss the uniqueness and the absence of unconditional $L^2$ stability. Using the kernel regularity established in the last section, we then prove a conditional stability estimate that covers both non-degenerate and degenerate situations and show the sharpness of its exponent.


\subsection{Uniqueness and \texorpdfstring{$L^2$}{L2} instability}

Throughout this subsection, we assume that $f\in C(\overline\Om)$. Recall from Section~\ref{sec:forward} that in this case, the observation kernel $K(t)=(S(t)f)(x_0)$, initially defined for $t>0$, extends continuously to $[0,T]$ by setting $K(0)=f(x_0)$.

We first establish the uniqueness for Problem~\ref{prob-ISP} under the additional assumption $f(x_0)\ne0$. Then by the continuity of \(K\) on \([0,T]\), there exists $\varepsilon_0\in(0,T)$ such that
\[
|K(t)|\ge\frac12|f(x_0)|>0,\quad0\le t\le\varepsilon_0.
\]
Let $q\in L^2(0,T)$ satisfy $\G q=0$ a.e.\ in $(0,T)$. Then by the definition \eqref{eq:global-observation-operator} of $\G$, we know $K*q=0$ a.e.\ in $(0,T)$. Hence, the Titchmarsh convolution theorem immediately yields $q=0$ a.e.\ in $(0,T)$. In particular, $\G$ is injective on $L^2(0,T)$.

The condition $f(x_0)\ne0$ is sufficient but not necessary. The same argument applies whenever $K$ is not identically zero almost everywhere on any interval $(0,\varepsilon)$ with $0<\varepsilon<T$.

We now turn to the instability of the inverse map in the $L^2$ topology. Since $K\in C[0,T]\subset L^2(0,T)$, the integral kernel $k(t,\tau)=\bm1_{(\tau,t)}K(t-\tau)$ of $\G$ satisfies
\[
\int_0^T\!\!\!\int_0^T|k(t,\tau)|^2\,\dd\tau\dd t=\int_0^T\!\!\!\int_0^t|K(t-\tau)|^2\,\dd\tau\dd t=\int_0^T(T-r)|K(r)|^2\,\dd r<\infty,
\]
implying that $\G:L^2(0,T)\longrightarrow L^2(0,T)$ is a Hilbert-Schmidt operator and thus compact. Under the uniqueness condition above, it is also injective. Therefore, the inverse $\G^{-1}:\Ran(\G)\longrightarrow L^2(0,T)$ can never be bounded, or otherwise the identity $I=\G^{-1}\G$ would be compact on $L^2(0,T)$. In other words, there is no constant $C>0$ such that
\[
\|q\|_{L^2(0,T)}\le C\|\G q\|_{L^2(0,T)},\quad\forall\,q\in L^2(0,T).
\]
As a result, one cannot expect any unconditional $L^2$ stability. In the sequel, we seek a stability estimate in a weaker norm and a conditional H\"older estimate under an a priori Sobolev bound.


\subsection{Stability theorem}

We now state the main theorem of this article, which covers all degeneracy orders $r\ge1$.

\begin{theorem}[Conditional stability]\label{thm:inverse-stability}
Let $r\in\N$ and
\[
u_0\in L^2(\Om),\quad f\in\Dinf^{(r)},\quad p_1,p_2\in L^2(0,T),
\]
where $\Dinf^{(r)}$ was defined in \eqref{eq:graph-class}. Assume that $A^j f$ is continuous at $x_0$ for $j=1,\dots,r-1,$ and
\begin{equation}\label{eq:higher-nondegeneracy}
(A^j f)(x_0)=0,\ j=0,\dots,r-2,\quad(A^{r-1}f)(x_0)\ne0.
\end{equation}
Then there exists a constant $C_{f,r}>0$ depending on $f,r$ such that
\begin{equation}\label{eq:higher-negative-estimate}
\norm{p_1-p_2}_{H^{-r}(0,T)}\le C_{f,r}\norm{\G(p_1-p_2)}_{L^2(0,T)}.
\end{equation}
Moreover, if $p_1,p_2\in H^m(0,T)$ and $\norm{p_i}_{H^m(0,T)}\le M$ $(i=1,2)$ for some $m\in\N$ and $M>0,$ then
\begin{equation}\label{eq:higher-holder}
\norm{p_1-p_2}_{L^2(0,T)}\le C_{m,r}(T)(2M)^{r/(m+r)}C_{f,r}^{m/(m+r)}
\norm{\G(p_1-p_2)}_{L^2(0,T)}^{m/(m+r)}.
\end{equation}
\end{theorem}

\begin{proof}
Writing $q=p_1-p_2$ and $g:=\G q$, we know $g=K*q$ by \eqref{eq:difference-Volterra}. Set $Q_r:=J^r q$. Since $K\in W^{r,\infty}(0,T)$ by Lemma~\ref{lem:kernel-regularity}, repeated integration by parts gives
\begin{equation}\label{eq:repeated-Volterra}
K*q=\sum_{j=0}^{r-1}K^{(j)}(0)J^{j+1}q+K^{(r)}*J^r q\quad\mbox{in }L^2(0,T).
\end{equation}
Indeed, performing integration by parts once and using $J q(0)=0$ yield
\[
K*q=K(0)J q+K'*J q.
\]
Repeating integration by parts $r$ times, we employ $(J^k q)^{(j)}(0)=0$ for $0\le j<k$ to obtain \eqref{eq:repeated-Volterra}. The terms involving the traces of $K$ at the origin are precisely $K^{(j)}(0)J^{j+1}q$.

According to Lemma~\ref{lem:kernel-regularity} and condition~\eqref{eq:higher-nondegeneracy}, we see $K^{(j)}(0)=0$ for $j=0,\dots,r-2$, while
\[
c_r:=K^{(r-1)}(0)=(-1)^{r-1}(A^{r-1}f)(x_0)\ne0.
\]
Hence \eqref{eq:repeated-Volterra} becomes
\[
g=c_r Q_r+K^{(r)}*Q_r.
\]
Dividing the above equality by $c_r$ gives a Volterra integral equation of the second kind
\begin{equation}\label{eq:higher-second-kind-scaled}
(I+V_a)Q_r=h,
\end{equation}
where
\[
(V_a v)(t):=\int_0^t a(t-\tau)v(\tau)\,\dd\tau,\quad a:=\frac{K^{(r)}}{c_r},\quad h:=\frac g{c_r}.
\]

We now estimate the kernel $a$. It follows from Lemma~\ref{lem:kernel-regularity} that
\[
\|K^{(r)}\|_{L^\infty(0,T)}\le\norm{A^r f}_{L^\infty(\Om)},
\]
and hence
\begin{equation}\label{eq:higher-a-Linfty}
\norm a_{L^\infty(0,T)}\le\frac{\norm{A^r f}_{L^\infty(\Om)}}{|(A^{r-1}f)(x_0)|}=:L.
\end{equation}
For $n\ge1$, we write
\[
a^{*n}:=\underbrace{a*\cdots*a}_n
\]
for the $n$-fold convolution of $a$ with itself. Then an induction with respect to $n$ provides the pointwise bound
\begin{equation}\label{eq:convolution-power-bound}
|a^{*n}(t)|\le\frac{L^nt^{n-1}}{(n-1)!},\quad 0<t<T,\ n\in\N.
\end{equation}
Indeed, the case of $n=1$ is exactly \eqref{eq:higher-a-Linfty}. If \eqref{eq:convolution-power-bound} holds for some $n\in\N$, then
\[
|a^{*(n+1)}(t)|\le\int_0^t|a(t-\tau)||a^{*n}(\tau)|\,\dd\tau\le L\int_0^t\frac{L^n\tau^{n-1}}{(n-1)!}\,\dd\tau=\frac{L^{n+1}t^n}{n!}.
\]
Therefore, integrating \eqref{eq:convolution-power-bound} over $(0,T)$ implies the $L^1$-norm bound
\[
\norm{a^{*n}}_{L^1(0,T)}\le\frac{(L T)^n}{n!},\quad n\in\N.
\]
Then we apply Young's inequality for convolutions to the identity $V_a^n v=a^{*n}*v$ to estimate
\begin{equation}\label{eq:Va-power-operator}
\norm{V_a^n}_{\mathcal L(L^2(0,T))}\le\norm{a^{*n}}_{L^1(0,T)}\le\frac{(LT)^n}{n!},\quad n\in\N.
\end{equation}
Since $V_a^0=I$, the above inequality also holds for $n=0$ and hence
\[
\sum_{n=0}^\infty\norm{V_a^n}_{\mathcal L(L^2(0,T))}\le\sum_{n=0}^\infty\frac{(LT)^n}{n!}=\e^{LT}<\infty,
\]
and hence the Neumann series $R=\sum_{n=0}^\infty(-V_a)^n$ converges in operator norm on $L^2(0,T)$. For its partial sums $R_N:=\sum_{n=0}^N(-V_a)^n$, it is readily seen that
\[
(I+V_a)R_N=R_N(I+V_a)=I+(-1)^N V_a^{N+1}.
\]
By \eqref{eq:Va-power-operator}, the remainder $(-1)^NV_a^{N+1}\longrightarrow0$ in $\mathcal L(L^2(0,T))$ as $N\to\infty$, indicating $R=(I+V_a)^{-1}$ and
\[
\norm{(I+V_a)^{-1}}_{\mathcal L(L^2(0,T))}\le\sum_{n=0}^\infty\frac{(LT)^n}{n!}=\e^{L T}.
\]
Then the solution to \eqref{eq:higher-second-kind-scaled} reads $Q_r=(I+V_a)^{-1}h=(I+V_a)^{-1}g/c_r$. Applying the above estimate and using the
definition of $L$ in \eqref{eq:higher-a-Linfty}, we arrive at
\begin{equation}\label{eq:higher-Q-bound}
\norm{Q_r}_{L^2(0,T)}\le\frac1{|(A^{r-1}f)(x_0)|}\exp\left(\frac{T\norm{A^r f}_{L^\infty(\Om)}}{|(A^{r-1}f)(x_0)|}\right)\norm g_{L^2(0,T)}=:C_{f,r}\norm g_{L^2(0,T)}.
\end{equation}

Next, we bound the $H^{-r}$ norm of $q$ in terms of $Q_r$. If $\varphi\in H_0^r(0,T)$, all endpoint traces up to the $(r-1)$-th order vanish, i.e.\ $\varphi^{(k)}(0)=\varphi^{(k)}(T)=0$ for $k=0,\dots,r-1$. Since $Q_r^{(r)}=q$ and $Q_r^{(k)}(0)=0$ for $k=0,\dots,r-1$, repeated integration by parts gives
\[
\dual q\varphi=\int_0^T Q_r^{(r)}(t)\varphi(t)\,\dd t=(-1)^r\int_0^T Q_r(t)\varphi^{(r)}(t)\,\dd t.
\]
Using $\norm\varphi_{H_0^r(0,T)}=\|\varphi^{(r)}\|_{L^2(0,T)}$ from \eqref{eq:H0k-definition}, we obtain
\[
\norm q_{H^{-r}(0,T)}=\sup_{\varphi\in H_0^r(0,T),\ \|\varphi^{(r)}\|_{L^2(0,T)}\le1}\left|\int_0^T Q_r(t)\varphi^{(r)}(t)\,\dd t\right|\le\norm{Q_r}_{L^2(0,T)}.
\]
Combining this with \eqref{eq:higher-Q-bound} immediately yields \eqref{eq:higher-negative-estimate}.

Now suppose that $p_1,p_2\in H^m(0,T)$ satisfy $\norm{p_i}_{H^m(0,T)}\le M$ for $i=1,2$. Then obviously
\[
\norm q_{H^m(0,T)}\le\norm{p_1}_{H^m(0,T)}+\norm{p_2}_{H^m(0,T)}\le2M.
\]
Applying Lemma~\ref{lem:time-interpolation} to $v=q\in H^m(0,T)$ yields
\begin{equation}\label{eq:higher-interpolation}
\norm q_{L^2(0,T)}\le C_{m,r}(T)\norm q_{H^{-r}(0,T)}^{m/(m+r)}\norm q_{H^m(0,T)}^{r/(m+r)}.
\end{equation}
Combining \eqref{eq:higher-negative-estimate} with the bound $\norm q_{H^m(0,T)}\le2M$ proves \eqref{eq:higher-holder}. In particular, if the observation data coincide, i.e.\ $g=0$ in $(0,T)$, then \eqref{eq:higher-negative-estimate} gives $q=0$ or equivalently $p_1=p_2$ a.e.\ in $(0,T)$.
\end{proof}

\begin{remark}
The exponent reflects the order of temporal smoothing at the observation point. The non-degenerate case $r=1$ gives $m/(m+1)$. Each additional vanishing generator trace increases the order of the negative norm by one and decreases the H\"older exponent accordingly. Thus moving the observation point away from the support of $f$ can weaken stability even when uniqueness is preserved.
\end{remark}

The next proposition shows that \eqref{eq:higher-nondegeneracy} can be satisfied for every $r\ge1$. The construction uses a finite linear combination of eigenfunctions and the invertibility of a Vandermonde matrix.

\begin{proposition}\label{prop:higher-profiles-exist}
Let $x_0\in\Om$ and $r\in\N$. Then there exists
a spatial component $f\in\Dinf^{(r)}$ such that
$A^j f$ is continuous at $x_0$ for $j=1,\dots,r-1$, and
\begin{equation}\label{eq:constructed-higher-profile}
(A^j f)(x_0)=0\ (j=0,\dots,r-2),\quad(A^{r-1}f)(x_0)\ne0.
\end{equation}
For $r=1$, the first set of conditions in \eqref{eq:constructed-higher-profile} is empty, so the condition reduces to $f(x_0)\ne0$. Consequently, the class of spatial components satisfying the conditions is nonempty for every degeneracy order $r\in\N$.
\end{proposition}

\begin{proof}
Since the embedding $\widetilde H^s(\Om)\hookrightarrow L^2(\Om)$ is compact and $A$ is positive and self-adjoint, $A$ has compact resolvent and there exists a complete orthonormal system $\{\phi_n\}_{n\in\N}$ of $L^2(\Om)$ such that
\[
A\phi_n=\lambda_n\phi_n,\quad0<\lambda_1\le\lambda_2\le\cdots,\quad\lambda_n\longrightarrow\infty\ (n\to\infty),
\]
where the eigenvalues are repeated according to multiplicity.

Fix $t_0>0$. For each $n$, define the function
\[
\phi_n(x):=\e^{t_0\lambda_n}(S(t_0)\phi_n)(x),\quad x\in\Om,
\]
which agrees almost everywhere with the original $L^2$ eigenfunction because $S(t_0)\phi_n=\e^{-t_0\lambda_n}\phi_n$ in $L^2(\Om)$. For every $x\in\Om$, applying Lemma~\ref{lem:point-evaluation} at the point $x$ implies
\[
|(S(t_0)\phi_n)(x)|\le p_\Om(2t_0,x,x)^{1/2}\|\phi_n\|_{L^2(\Om)},
\]
and \eqref{eq:kernel-domination} yields $p_\Om(2t_0,x,x)\le p_{\R^d}(2t_0,0)$. Since $\|\phi_n\|_{L^2(\Om)}=1$, we obtain
\[
\|\phi_n\|_{L^\infty(\Om)}\le\e^{t_0\lambda_n}p_{\R^d}(2t_0,0)^{1/2}<\infty.
\]
Moreover, the heat kernel representation
\[
(S(t_0)\phi_n)(x)
=\int_\Om p_\Om(t_0,x,y)\phi_n(y)\,\dd y.
\]
For each fixed $t_0>0$, the heat-kernel estimates in
\cite{ChenKimSong2010} imply that $S(t_0)\phi_n$
extends continuously to $\overline\Om$ and vanishes
on $\partial\Om$. Since
$S(t_0)\phi_n=e^{-t_0\lambda_n}\phi_n$,
every finite linear combination of eigenfunctions,
as well as every power of $A$ applied to such a combination,
belongs to $C(\overline\Om)$.

We claim that infinitely many distinct eigenvalues are visible at $x_0$, in the sense that some eigenfunction in each corresponding eigenspace is nonzero at $x_0$. Fix $t>0$ and set $h_t(y):=p_\Om(t/2,x_0,y)$. By the Chapman-Kolmogorov equation, we have $\|h_t\|_{L^2(\Om)}^2=p_\Om(t,x_0,x_0)$, while the symmetry and the eigenfunction identity indicate
\[
(h_t,\phi_n)_{L^2(\Om)}=(S(t/2)\phi_n)(x_0)=\e^{-t\lambda_n/2}\phi_n(x_0).
\]
Parseval's identity therefore gives
\begin{equation}
\label{eq:diagonal-spectral-parseval}
p_\Om(t,x_0,x_0)=\sum_{n=1}^{\infty}\e^{-t\lambda_n}|\phi_n(x_0)|^2,
\quad t>0.
\end{equation}
Suppose, on the contrary, that only finitely many distinct eigenvalues are visible at $x_0$. Since $A$ has compact resolvent, every eigenspace is finite dimensional, so only finitely many terms in \eqref{eq:diagonal-spectral-parseval} can be nonzero. The right-hand side would then remain bounded as $t\to0$, contradicting the interior diagonal estimate
\[
p_\Om(t,x_0,x_0)\asymp t^{-d/(2s)}\quad(t\to0)
\]
from \eqref{eq:interior-diagonal-bound}. Hence infinitely many distinct eigenvalues are visible at $x_0$.

Choose $r$ distinct eigenvalues visible at $x_0$ and, for simplicity, relabel them as $\lambda_1,\dots,\lambda_r$. Choose corresponding eigenfunctions $\phi_1,\dots,\phi_r$ satisfying
\[
A\phi_k=\lambda_k\phi_k,\quad\phi_k(x_0)\ne0\ (k=1,\dots,r).
\]
Then the Vandermonde matrix $V:=(\lambda_k^j)_{0\le j\le r-1,\,1\le k\le r}$ is invertible because \(\lambda_k\) are distinct. Hence its first \(r-1\) rows are linearly independent. The \((r-1)\times r\) matrix formed by these rows has rank \(r-1\), so its null space is one-dimensional. Choosing a nonzero vector \(a=(a_1,\dots,a_r)^\top\) in this null space, we obtain
\begin{equation}\label{eq:Vandermonde-r-2}
\sum_{k=1}^r a_k\lambda_k^j=0,\quad j=0,\dots,r-2.
\end{equation}
Since $V$ is invertible and $a\ne0$, the product of its last row with $a$ cannot vanish; otherwise $Va=0$. Therefore
\begin{equation}\label{eq:Vandermonde-r-1}
\sum_{k=1}^r a_k\lambda_k^{r-1}\ne0.    
\end{equation}
Define
\[
f:=\sum_{k=1}^r\frac{a_k}{\phi_k(x_0)}\phi_k.
\]
Since $f$ is a finite linear combination of eigenfunctions, $f\in D(A^j)$ for every $j\in\N$ and
\[
A^j f=\sum_{k=1}^r\frac{a_k\lambda_k^j}{\phi_k(x_0)}\phi_k,\quad j=0,1,\dots.
\]
The continuity and boundedness up to the boundary established above show that $f\in C(\overline\Om)$ and $A^j f\in L^\infty(\Om)$ for $j=1,\dots,r$, so $f\in\Dinf^{(r)}$. Evaluating at $x_0$ gives
\[
(A^j f)(x_0)=\sum_{k=1}^r a_k\lambda_k^j,
\]
so \eqref{eq:Vandermonde-r-2} and \eqref{eq:Vandermonde-r-1} yield $(A^j f)(x_0)=0$ for $j=0,\dots,r-2$ and $(A^{r-1}f)(x_0)\ne0$. This validates \eqref{eq:constructed-higher-profile}.
\end{proof}

The exponent $m/(m+r)$ in Theorem~\ref{thm:inverse-stability} follows from the interpolation. The next proposition shows that it cannot be increased uniformly on the $H^m$ prior ball.

\begin{proposition}\label{prop:exponent-sharpness}
Let $r,m\in\N$ and $M>0$ be constants. Let $K\in W^{r,\infty}(0,T)$ satisfy
\[
K^{(j)}(0)=0\ (j=0,\dots,r-2),\quad K^{(r-1)}(0)\ne0.
\]
Then there are no constants $\mu>m/(m+r)$ and $C>0$ such that
\begin{equation}\label{eq:hypothetical-better-rate-general}
\norm q_{L^2(0,T)}\le C\norm{K*q}_{L^2(0,T)}^\mu
\end{equation}
holds for every $q\in H^m(0,T)$ with $\norm q_{H^m(0,T)}\le M$. Consequently the exponent $m/(m+r)$ obtained in Theorem~$\ref{thm:inverse-stability}$ is sharp on the Sobolev prior ball.
\end{proposition}

\begin{proof}
Fix $\eta\in C_c^\infty(0,1)\setminus\{0\}$ and put
\[
B_m:=\left(\sum_{j=0}^m\|\eta^{(j)}\|_{L^2(0,1)}^2\right)^{1/2},\quad c:=\frac M{B_m}.
\]
For $0<\varepsilon<\min\{1,T\}$, define
\[
q_\varepsilon(t):=c\,\varepsilon^{m-1/2}\eta\left(\frac{T-t}{\varepsilon}\right),\quad 0<t<T.
\]
Then the support of $q_\varepsilon$ is contained in $(T-\varepsilon,T)$. For each $j=0,\dots,m$, direct calculation yields
\[
q_\varepsilon^{(j)}(t)=c\,\varepsilon^{m-1/2}(-\varepsilon)^{-j}\eta^{(j)}\left(\frac{T-t}{\varepsilon}\right),
\]
by which we further calculate
\[
\|q_\varepsilon^{(j)}\|_{L^2(0,T)}^2=\int_{T-\varepsilon}^T\left|c\,\varepsilon^{m-j-1/2}\eta^{(j)}\left(\frac{T-t}{\varepsilon}\right)\right|^2\dd t=c^2\varepsilon^{2m-2j}\|\eta^{(j)}\|_{L^2(0,1)}^2.
\]
Consequently, we obtain
\begin{equation}\label{eq:localized-sharpness-norms}
\|q_\varepsilon\|_{H^m(0,T)}\le M,\quad\|q_\varepsilon\|_{L^2(0,T)}=c\|\eta\|_{L^2(0,1)}\varepsilon^m.
\end{equation}

For $r\ge2$, the vanishing traces and the integral Taylor formula imply
\[
K(t)=\frac1{(r-2)!}\int_0^t(t-\tau)^{r-2}K^{(r-1)}(\tau)\,\dd\tau,\quad|K(t)|\le\frac{\|K^{(r-1)}\|_{L^\infty}}{(r-1)!}t^{r-1}.
\]
For $r=1$, the boundedness of $K$ gives the corresponding bound. Thus, for all $r\in\N$, there exists a constant $B_K>0$ independent of $\varepsilon$ such that
\[
\|K\bm1_{(0,\varepsilon)}\|_{L^1(\R)}\le B_K\varepsilon^r,
\]
where the truncated kernel is extended by zero.

Now we extend $q_\varepsilon$ by zero to $\R$. In $(0,T)$, we see $K*q_\varepsilon=(K\bm1_{(0,\varepsilon)})*q_\varepsilon$ because both sides vanish for $t\le T-\varepsilon$, while $t-\tau\in(0,\varepsilon)$ for $T-\varepsilon<t<T$. Applying Young's inequality for convolutions on $\R$ and restricting to $(0,T)$ gives
\begin{equation}\label{eq:general-osc-data-size}
\|K*q_\varepsilon\|_{L^2(0,T)}\le B_K\varepsilon^r\|q_\varepsilon\|_{L^2(0,T)}=B_K c\|\eta\|_{L^2(0,1)}\varepsilon^{m+r}.
\end{equation}
If \eqref{eq:hypothetical-better-rate-general} held with some $\mu>m/(m+r)$, then \eqref{eq:localized-sharpness-norms}--\eqref{eq:general-osc-data-size} would imply
\[
c\|\eta\|_{L^2(0,1)}\varepsilon^m\le C(B_Kc\|\eta\|_{L^2(0,1)})^\mu\varepsilon^{(m+r)\mu}
\]
for every sufficiently small $\varepsilon$. Consequently, dividing by $\varepsilon^m$ and passing $\varepsilon\to0$ immediately yield a contradiction due to $(m+r)\mu-m>0$. This proves the claimed sharpness.
\end{proof}

\begin{remark}
The above proof establishes the optimality of the exponent for estimates that hold uniformly on the Sobolev prior ball. It does not imply that every source or noise realization attains this rate. The localized family also shows how the finite observation interval and the vanishing order of the kernel at $t=0$ limit sensitivity to sources concentrated near $t=T$.
\end{remark}


\section{Regularization algorithm and numerical experiments}\label{sec:numerics}

In this section, we first establish the convergence rate of Tikhonov regularization and then present numerical experiments that illustrate the theoretical results.


\subsection{Tikhonov regularization and convergence analysis}

The conditional stability estimate in Theorem~\ref{thm:inverse-stability} leads directly to Tikhonov regularization for noisy one-point observations. We use an $H^m(0,T)$ penalty, consistent with the a priori smoothness class appearing in the conditional stability estimate, and select the regularization parameter by Morozov's discrepancy principle. As shown below, this a posteriori choice preserves the conditional convergence rate implied by the stability estimate.

\begin{theorem}[Convergence under Morozov's discrepancy principle]\label{thm:algorithm-convergence}
Let $r,m\in\N$ and the assumption on the spatial component $f$ in Theorem~$\ref{thm:inverse-stability}$ hold. Let $p^\dagger\in H^m(0,T)$ satisfy $\|p^\dagger\|_{H^m(0,T)}\le M$ for some $M>0$. Let $y^\delta\in L^2(0,T)$ be the noisy data satisfying $\|y^\delta-\G p^\dagger\|_{L^2(0,T)}\le\delta$ with the noise level $\delta>0$, and assume that $\|y^\delta\|_{L^2(0,T)}>\tau\delta$ for some constant $\tau>1$. For every $\alpha>0,$ let
\[
p_\alpha^\delta:=\operatorname*{arg\,min}_{p\in H^m(0,T)}\left\{\|\G p-y^\delta\|_{L^2(0,T)}^2+\alpha\|p\|_{H^m(0,T)}^2\right\},
\]
and choose $\alpha=\alpha(\delta,y^\delta)>0$ such that
\begin{equation}\label{eq:morozov-discrepancy}
\|\G p_\alpha^\delta-y^\delta\|_{L^2(0,T)}=\tau\delta.
\end{equation}
Then there exist at least one $\alpha$ satisfying $\eqref{eq:morozov-discrepancy},$ and the corresponding minimizer is unique and satisfies
\begin{equation}\label{eq:tikhonov-rate}
\|p_\alpha^\delta-p^\dagger\|_{L^2(0,T)}\le C_{m,r}(T)(2M)^{r/(m+r)}(C_{f,r}(1+\tau))^{m/(m+r)}\delta^{m/(m+r)}.
\end{equation}
Consequently $p_\alpha^\delta\longrightarrow p^\dagger$ in $L^2(0,T)$ as$\delta\to0$.
\end{theorem}

\begin{proof}
The estimate \eqref{eq:Gf-L2-bound} shows that $\G:L^2(0,T)\longrightarrow L^2(0,T)$ is bounded, hence so is its restriction to $H^m(0,T)$. Meanwhile, the functional
\[
\mathcal J_\alpha(p):=\|\G p-y^\delta\|_{L^2(0,T)}^2+\alpha\|p\|_{H^m(0,T)}^2
\]
is coercive, strictly convex, and weakly lower semi-continuous on the Hilbert space $H^m(0,T)$. Then the standard argument of the calculation of variations gives the unique existence of a minimizer. On the other hand, the existence of $\alpha>0$ satisfying the discrepancy relation
\eqref{eq:morozov-discrepancy} under the non-triviality assumption is standard (see e.g.\ \cite[Chapter~4]{EnglHankeNeubauer1996}).

Next, comparing the difference of $\mathcal J_\alpha$ at $p_\alpha^\delta$ and $p^\dagger$ gives
\[
\|\G p_\alpha^\delta-y^\delta\|_{L^2(0,T)}^2+\alpha\|p_\alpha^\delta\|_{H^m(0,T)}^2\le\delta^2+\alpha M^2.
\]
Utilizing \eqref{eq:morozov-discrepancy} and $\tau>1$, we obtain
\[
\|p_\alpha^\delta\|_{H^m(0,T)}\le M,\quad\|p_\alpha^\delta-p^\dagger\|_{H^m(0,T)}\le2M.
\]
Thus the triangle inequality yields
\[
\|\G(p_\alpha^\delta-p^\dagger)\|_{L^2(0,T)}\le(1+\tau)\delta.
\]
Applying \eqref{eq:higher-negative-estimate} and the interpolation estimate \eqref{eq:higher-interpolation}, we obtain
\[
\|p_\alpha^\delta-p^\dagger\|_{L^2(0,T)}\le C_{m,r}(T)(C_{f,r}(1+\tau)\delta)^{m/(m+r)}(2M)^{r/(m+r)},
\]
which is exactly \eqref{eq:tikhonov-rate}.
\end{proof}


\subsection{Numerical experiments}

We consider two temporal sources and reconstruct each from a nondegenerate observation point ($r=1$) and a first-order degenerate one $(r=2)$. In the numerical experiments, we set
\[
\Om=(-1,1)^2,\quad s=0.4,\quad T=1,\quad m=1,\quad u_0=0.
\]


\subsubsection{Discretization and observation matrices}

Let \(N_s\) denote the number of uniform cells per coordinate direction and set \(h=2/N_s\), \(N_x=N_s^2\). At the Cartesian cell midpoints \(\{x_i\}_{i=1}^{N_x}\) we use the midpoint quadrature
\[
(A_h v)_i=C_{2,s}\left(\sum_{j\ne i}w_{i j}(v_i-v_j)+b_i v_i\right),\quad w_{i j}=\frac{h^2}{|x_i-x_j|^{2+2s}}.
\]
Here the exterior contribution is given by the exact polar integral
\[
b_i=\frac1{2s}\int_0^{2\pi}\rho_i(\theta)^{-2s}\,\dd\theta,
\]
where $\rho_i(\theta)$ denotes the distance from $x_i$ to $\partial\Om$ along the direction $e_\theta=(\cos\theta,\sin\theta)$. This integral is approximated by the midpoint rule using $N_\theta$ equally spaced directions. The matrix \(A_h\) is symmetric and positive-definite.

Decompose \(A_h=V\Lambda V^\top\) with \(V\) orthogonal and \(\Lambda=\mathrm{diag}(\lambda_1,\dots,\lambda_{N_x})\). For the standard basis vector \(e_s\) corresponding to \(x_s\), the observation kernel is
\[
K_h(t)=e_s^\top\e^{-tA_h}f_h=\sum_{\ell=1}^{N_x}a_\ell\e^{-\lambda_\ell t},\quad a_\ell=(e_s^\top V_\ell)(V_\ell^\top f_h).
\]
We use \(N_t\) uniform temporal cells of length \(\Delta t=T/N_t\) and continuous piecewise linear temporal functions whose nodal value vector is \(\bm p=(p_0,\dots,p_{N_t})^\top\). Each exponential mode is integrated exactly on every cell:
\[
z_{\ell,j}=\e^{-\lambda_\ell\Delta t}z_{\ell,j-1}+b_{\ell,L}p_{j-1}+b_{\ell,R}p_j,\quad z_{\ell,0}=0,
\]
where
\[
b_{\ell,R}:=\frac1{\lambda_\ell}-\frac{1-\e^{-\lambda_\ell\Delta t}}{\Delta t\,\lambda_\ell^2},\quad b_{\ell,L}:=\frac{1-\e^{-\lambda_\ell\Delta t}}{\lambda_\ell}-b_{\ell,R}.
\]
The model data at \(t_j\) are \(y_j=\sum_\ell a_\ell z_{\ell,j}\). The discrete Tikhonov reconstruction is obtained by solving the linear system
\[
\left(G_{h,N_t}^\top WG_{h,N_t}+\alpha R\right)\bm p_\alpha^\delta=G_{h,N_t}^\top W\bm y^\delta,
\]
where \(W=\Delta t\,\mathrm{diag}(1/2,1,\dots,1,1/2)\), \(R=B+D\), and \(B,D\) are the mass and stiffness matrices of the piecewise linear basis, so that
\[
\|p_h\|_{H^1(0,T)}^2=\bm p^\top R\bm p.
\]
The regularization parameter is selected by the discrete Morozov principle by
\[
\|G_{h,N_t}\bm p_\alpha^\delta-\bm y^\delta\|_W=\tau\delta,\quad\tau>1.
\]


\subsubsection{Numerical reconstruction}

We consider two temporal sources of different regularity: a smooth source
\[
p_1^\dagger(t):=1+0.25\cos(\pi t),
\]
and a continuous but non-smooth source
\[
p_2^\dagger(t):=\begin{cases}
1-\dfrac{|t-0.5|}{0.3}, & |t-0.5|\le0.3,\\[2mm]
0, & \mbox{else}.
\end{cases}
\]
The known spatial component of the source term is
\[
f(x):=\begin{cases}
\exp\left(1-\dfrac1{1-(|x|/0.75)^2}\right),& |x|<0.75,\\[2mm]
0, & \mbox{else}.
\end{cases}
\]
At \(x_0=(0,0)\), we have \(f(x_0)=1\) and hence \(x_0\) is nondegenerate with \(r=1\). At \(x_1=(0.8,0)\), we have \(f(x_1)=0\). Since \(x_1\) lies outside the support of \(f\), the function \(y\longmapsto|x_1-y|^{-2-2s}f(y)\) is bounded but integrable on \(\R^2\). Therefore, we see
\[
(A f)(x_1)=-C_{2,s}\int_{\R^2}\frac{f(y)}{|x_1-y|^{2+2s}}\,\dd y<0,
\]
because \(f\ge0\) and \(f\not\equiv0\). Hence \(f(x_1)=0\) and \((A f)(x_1)\ne0\), so \(x_1\) is a first-order degenerate observation point with \(r=2\).

Throughout, we fix
\[
N_s=15,\quad N_\theta=512,\quad N_t=800,\quad \tau=1.01.
\]
For the convergence rate experiment, we use \(N_\rho=13\) logarithmically spaced noise levels from \(10^{-4}\) to \(10^{-1}\). At each noise level a single normalized Gaussian perturbation is used, and the corresponding reconstruction is computed by the Morozov principle. All other settings are kept identical; the differences between the \(r=1\) and \(r=2\) results therefore reflect the change of degeneracy order.

For a prescribed relative noise level \(\rho\), let \(\bm\xi\) be a standard Gaussian vector. We define
\[
\bm y^\delta:=\bm y+\delta\bm\eta,\quad\delta:=\rho\|\bm y\|_W,\quad\bm\eta:=\frac{\bm\xi}{\|\bm\xi\|_W},
\]
so that \(\|\bm y^\delta-\bm y\|_W=\delta\). For each noise level \(\rho_k\), the relative \(L^2\) error of the corresponding reconstruction
is
\[
\varepsilon_k:=\frac{\|\widehat{\bm p}_{\rho_k}-\bm p^\dagger\|_W}{\|\bm p^\dagger\|_W},
\]
where \(\bm p^\dagger\) denotes the nodal vector of the true temporal source.

The empirical slope \(\beta\) is the ordinary least-squares slope, namely
\[
\beta:=\operatorname*{arg\,min}_{b\in\R}\min_{a\in\R}\sum_{k=1}^{N_\rho}(\log\varepsilon_k-a-b\log\rho_k)^2.
\]
The theoretical conditional exponents for \(m=1\) are \(\gamma_1=1/2\) and \(\gamma_2=1/3\).

\begin{figure}[ht!]\centering
\subfigure[exact source and reconstructed sources]{\includegraphics[width=0.42\textwidth]{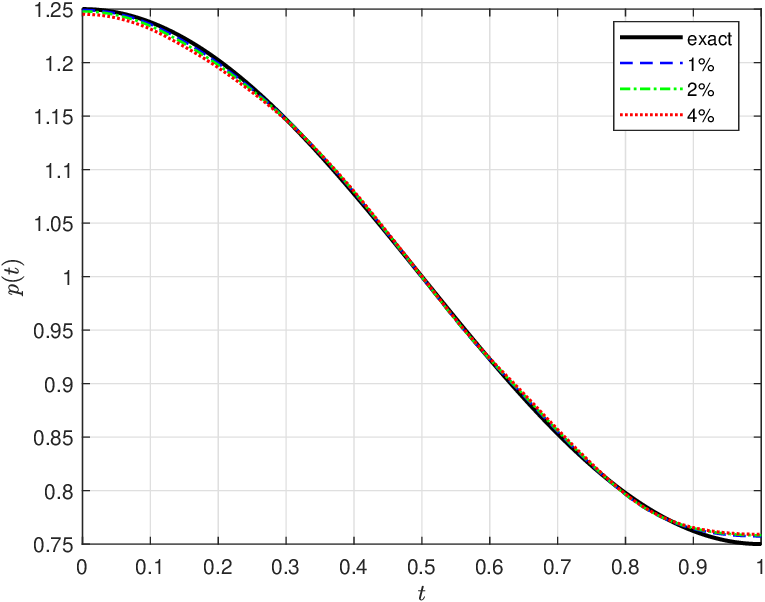}}
\subfigure[relative \(L^2\) errors at the \(N_\rho\)
noise levels]{\includegraphics[width=0.42\textwidth]{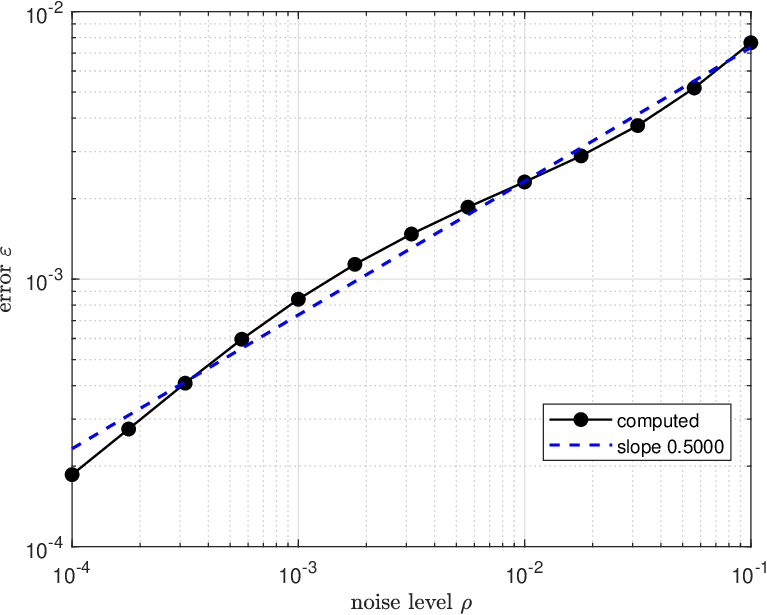}}
\caption{Recovery of \(p_1^\dagger\) from the nondegenerate point \(x_0\) (\(r=1\)).}
\label{fig:p1-r1}
\end{figure}

\begin{figure}[ht!]\centering
\subfigure[exact source and reconstructed sources]{\includegraphics[width=0.42\textwidth]{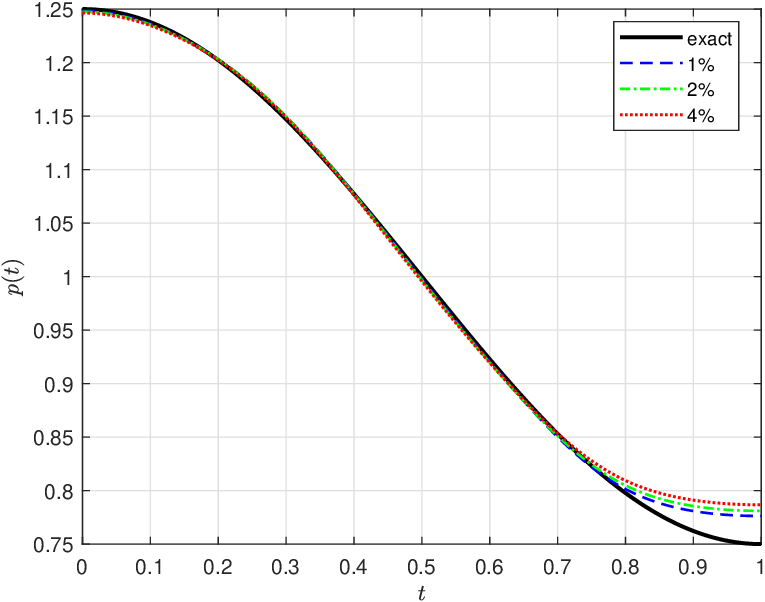}}
\subfigure[relative \(L^2\) errors at the \(N_\rho\)
noise levels]{\includegraphics[width=0.42\textwidth]{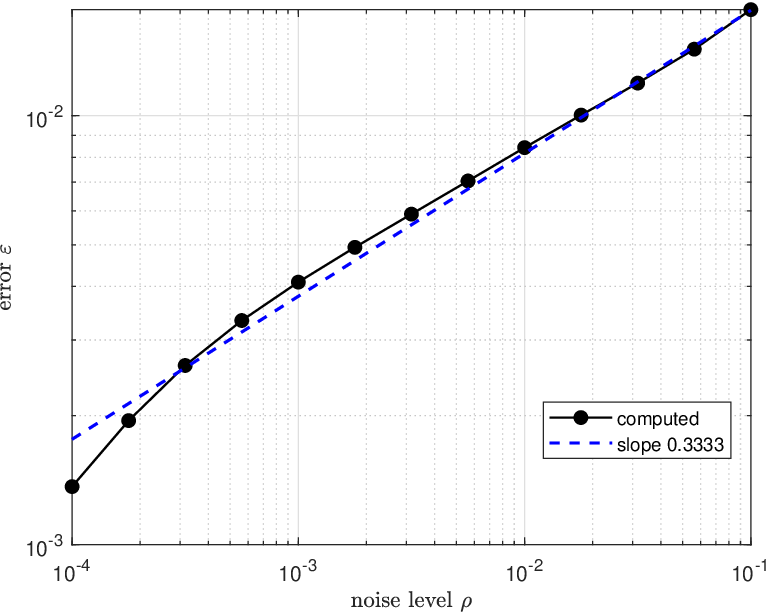}}
\caption{Recovery of \(p_1^\dagger\) from the first-order degenerate point \(x_1\) (\(r=2\)).}
\label{fig:p1-r2}
\end{figure}

\begin{figure}[ht!]\centering
\subfigure[exact source and reconstructed sources]{\includegraphics[width=0.42\textwidth]{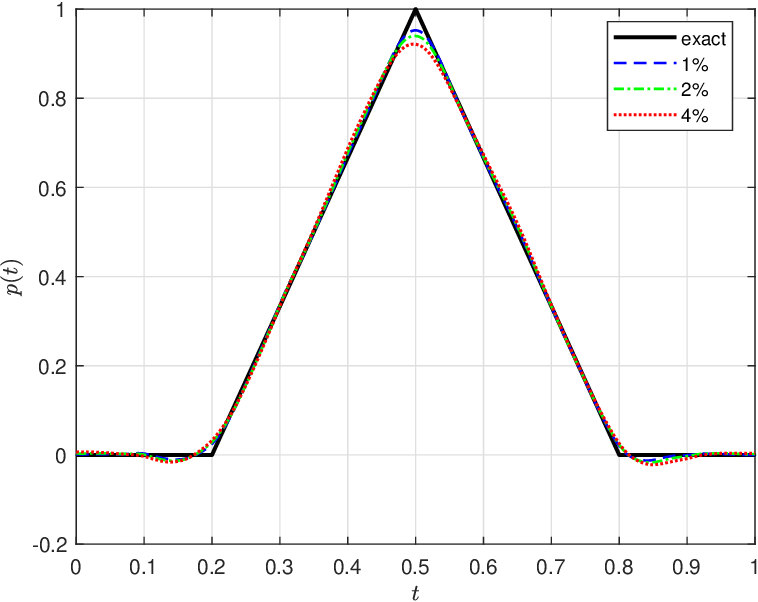}}
\subfigure[relative \(L^2\) errors at the \(N_\rho\)
noise levels]{\includegraphics[width=0.42\textwidth]{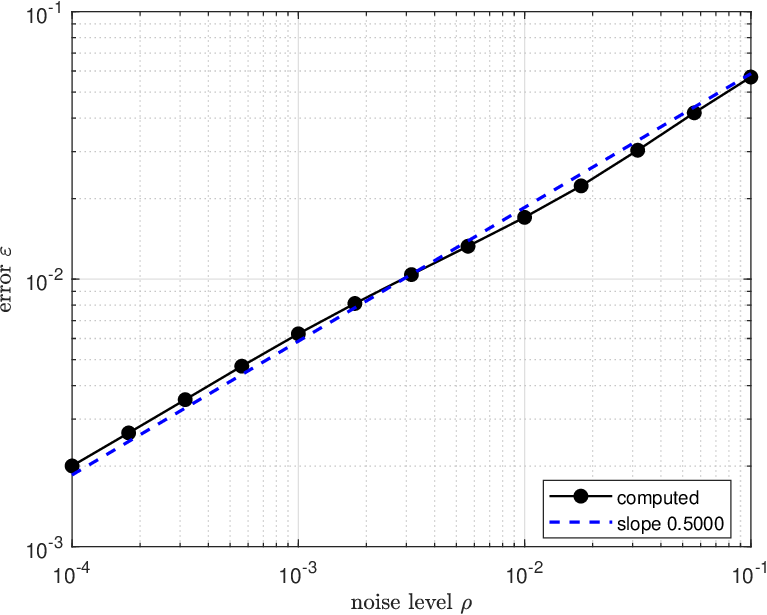}}
\caption{Recovery of \(p_2^\dagger\) from the nondegenerate point \(x_0\) (\(r=1\)).}
\label{fig:p2-r1}
\end{figure}

\begin{figure}[ht!]\centering
\subfigure[exact source and reconstructed sources]{\includegraphics[width=0.42\textwidth]{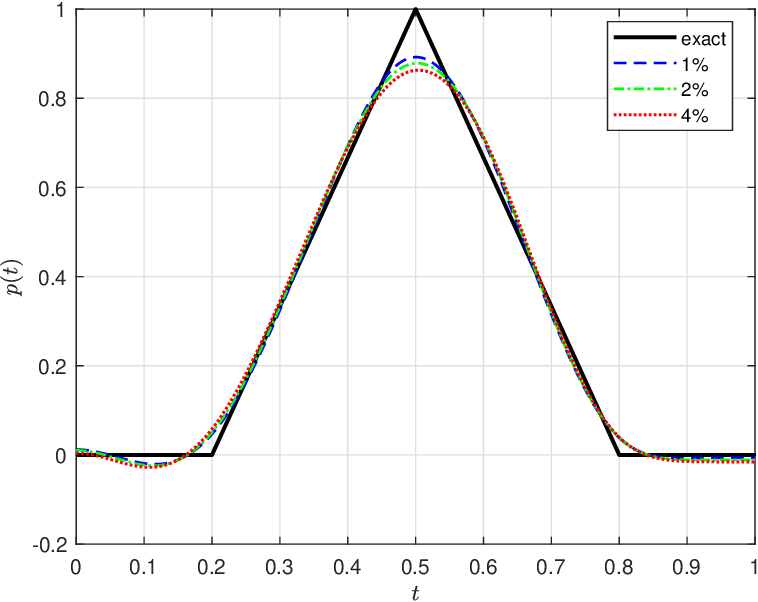}}
\subfigure[relative \(L^2\) errors at the \(N_\rho\)
noise levels]{\includegraphics[width=0.42\textwidth]{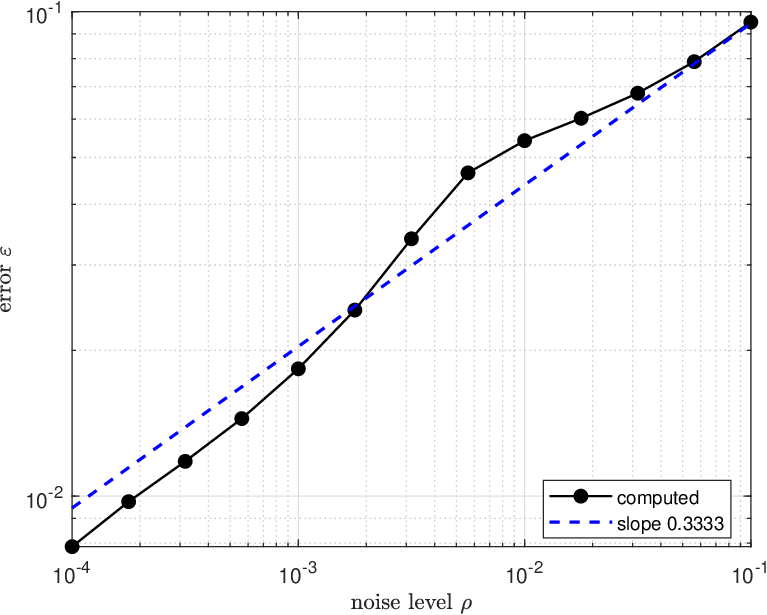}}
\caption{Recovery of \(p_2^\dagger\) from the first-order degenerate point \(x_1\) (\(r=2\)).}
\label{fig:p2-r2}
\end{figure}

\begin{table}[ht!]
\centering
\caption{Relative $L^2$ reconstruction errors at the displayed noise levels and the fitted log-log slope \(\beta\) of the full error curve.}
\label{tab:results}
\begin{tabular}{@{}llccccc@{}}
\toprule
Source & Order & Theoretical exponent
& \(\rho=1\%\) & \(\rho=2\%\) & \(\rho=4\%\) & \(\beta\)\\
\midrule
\(p_1^\dagger\) & \(r=1\) & \(1/2\)
& \(0.2309\%\) & \(0.3035\%\) & \(0.4245\%\) & \(0.5068\)\\
\(p_1^\dagger\) & \(r=2\) & \(1/3\)
& \(0.8425\%\) & \(1.0392\%\) & \(1.2803\%\) & \(0.3484\)\\
\(p_2^\dagger\) & \(r=1\) & \(1/2\)
& \(1.7024\%\) & \(2.3693\%\) & \(3.4615\%\) & \(0.4735\)\\
\(p_2^\dagger\) & \(r=2\) & \(1/3\)
& \(5.4165\%\) & \(6.1627\%\) & \(7.1847\%\) & \(0.3772\)\\
\bottomrule
\end{tabular}
\end{table}

Figures~\ref{fig:p1-r1}--\ref{fig:p2-r2} show the reconstruction and the convergence rate for each pair consisting of a temporal source and a sensor. In the convergence rate panels, each marker is the error of the single realization at that noise level. The dashed reference curves have the theoretical slope \(\gamma_r\), with only their vertical offset fitted to the computed errors. For \(p^{\dagger}_1\), the error is visibly larger near \(t=T\) than near \(t=0\), consistent with Proposition~\ref{prop:exponent-sharpness}: sources concentrated near the right endpoint produce a signal that decays faster than the source itself, making recovery intrinsically more ill-posed.

Table~\ref{tab:results} reports, for each pair consisting of a temporal source and a sensor, the relative \(L^2\) errors at the displayed noise levels together with the fitted slope \(\beta\) of the full error curve. The slopes are consistent with theory: for the nondegenerate case, \(0.5068\) and \(0.4735\) are close to \(1/2\); for the first-order degenerate case, \(0.3484\) and \(0.3772\) are shifted toward \(1/3\). Thus, the empirical slopes separate the two degeneracy orders in the direction predicted by the theory.

Further features are consistent with the theory. First, for a fixed source, moving the observation point from \(x_0\) to \(x_1\) increases the reconstruction error at every noise level. This quantifies the loss of stability predicted by Theorem~\ref{thm:inverse-stability}: the conditional exponent drops from \(1/2\) to \(1/3\). Second, for a fixed observation point, the non-smooth source \(p_2^\dagger\) is reconstructed much less accurately than the smooth source \(p_1^\dagger\), in both the nondegenerate and the degenerate configurations. This is consistent with the fact that the corner of \(p_2^\dagger\) at \(t=0.5\) excites higher-frequency modes that are more strongly attenuated by the observation kernel, whereas \(p_1^\dagger\) is dominated by low-frequency terms. In summary, the numerical experiments reproduce the two main qualitative predictions of the stability analysis, and the reconstruction is more sensitive to noise in the degenerate case. 


\section{Concluding remarks}\label{sec:discussion}

The theoretical results established in this paper show that the stability of temporal source recovery from a single interior observation depends on both the known spatial component of the source term as well as the sensor location. In particular, the order of the first nonzero generator trace at the sensor determines the loss of derivatives in the inversion and the resulting conditional stability exponent. The numerical experiments support these conclusions. At the degenerate sensor, the reconstruction errors are larger and decay more slowly as the noise level decreases, consistent with the predicted loss of stability. These findings suggest that the sensor location should take into account the spatial component and its generator traces, together with practical measurement constraints.

The Volterra formulation also allows the analysis to extend beyond the integral fractional Laplacian with $0<s<1$ and a Dirichlet exterior condition.
In particular, the same approach applies to the classical heat equation with $s=1$ and a homogeneous Dirichlet boundary condition. Under the corresponding regularity and non-degeneracy assumptions, the weak stability estimate, the conditional $L^2$ stability estimate with the sharp H\"older exponent $m/(m+r)$, and the associated convergence rate for Tikhonov regularization remain valid.


\section*{Acknowledgments}

This work was partially supported by the National Natural Science Foundation of China (No.\! 12271277) and the Open Research Fund of Key Laboratory of Nonlinear Analysis \& Applications (Central China Normal University), Ministry of Education, China. The first author thanks Ningbo Youth Leading Talent Project (No.\! 2024QL045). The second author is supported by JSPS KAKENHI Grant Numbers JP23KK0049 and JP26K06926, Guangdong Basic and Applied Basic Research Foundation (No.\! 2025A1515012248) and FY2025 MUSUBIME of Kyoto University.


\begin{thebibliography}{99}

\bibitem{AdamsFournier2003}
R.A. Adams, {\it Sobolev Spaces}, Academic Press, 1975.

\bibitem{AlbarrakEtAl2026}
A. Albarrak, M. Benoudi, M. Ould Sidi, I.O. Ahmed, H. Ould Sidi, An inverse problem for recovering a time-dependent source in time fractional diffusion-wave models governed by the integral fractional Laplacian, {\it Chaos Solitons Fractals} {\bf205} (2026): 117887.

\bibitem{BenSalahLiu2026}
M. BenSalah, Y. Liu, Inverse $t$-source problem and a strict positivity property for coupled subdiffusion systems, {\it Fract. Calc. Appl. Anal.} {\bf29} (2026): 2057--2100.

\bibitem{BogdanGrzywnyRyznar2010}
K. Bogdan, T. Grzywny, M. Ryznar, Heat kernel estimates for the fractional Laplacian with Dirichlet conditions, {\it Ann. Probab.} {\bf38} (2010): 1901--1923.

\bibitem{BonitoPasciak2015}
A. Bonito, J. E. Pasciak, Numerical approximation of fractional powers of elliptic operators, {\it Math. Comp.} {\bf84} (2015): 2083--2110.

\bibitem{BucurValdinoci2016}
C. Bucur, E. Valdinoci, {\it Nonlocal Diffusion and Applications}, Springer, 2016.

\bibitem{CaffarelliSilvestre2007}
L. Caffarelli, L. Silvestre, An extension problem related to the fractional Laplacian, {\it Comm. Partial Differential Equations} {\bf32} (2007): 1245--1260.

\bibitem{CannonEsteva1986}
J.R. Cannon, S.P. Esteva, An inverse problem for the heat equation, {\it Inverse Problems} {\bf2} (1986): 395.

\bibitem{ChenKimSong2010}
Z.-Q. Chen, P. Kim, R. Song, Heat kernel estimates for the Dirichlet fractional Laplacian, {\it J. Eur. Math. Soc.} {\bf12} (2010): 1307--1329.

\bibitem{ChengEtAl2009}
J. Cheng, J. Nakagawa, M. Yamamoto, T. Yamazaki, Uniqueness in an inverse problem for a one-dimensional fractional diffusion equation, {\it Inverse Problems} {\bf25} (2009): 115002.

\bibitem{Davies1989}
E.B. Davies, {\it Heat Kernels and Spectral Theory}, Cambridge University Press, 1989.

\bibitem{DiNezzaPalatucciValdinoci2012}
E. Di Nezza, G. Palatucci, E. Valdinoci, Hitchhiker's guide to the fractional Sobolev spaces, {\it Bull. Sci. Math.} {\bf136} (2012): 521--573.

\bibitem{EnglHankeNeubauer1996}
H.W. Engl, M. Hanke, A. Neubauer, {\it Regularization of Inverse Problems}, Kluwer Academic, 1996.

\bibitem{FarcasLesnic2006}
A. Farcas, D. Lesnic, The boundary-element method for the determination of a heat source dependent on one variable, {\it J. Eng. Math.}, {\bf54} (2006): 375--388.

\bibitem{FelsingerKassmann2013}
M. Felsinger, M. Kassmann, Local regularity for parabolic nonlocal operators, {\it Comm. Partial Differential Equations} {\bf38} (2013): 1539--1573.

\bibitem{GripenbergLondenStaffans1990}
G. Gripenberg, S.-O. Londen, O. Staffans, {\it Volterra Integral and Functional Equations}, Cambridge University Press, 1990.

\bibitem{JinRundell2015}
B. Jin, W. Rundell, A tutorial on inverse problems for anomalous diffusion processes, {\it Inverse Problems} {\bf31} (2015): 035003.

\bibitem{LiWei2018}
Y.S. Li, T. Wei, An inverse time-dependent source problem for a time--space fractional diffusion equation, {\it Appl. Math. Comput.} {\bf336} (2018): 257--271.

\bibitem{LionsMagenes1972}
J.-L. Lions, E. Magenes, {\it Non-Homogeneous Boundary Value Problems and Applications} Vol I, Springer, 1972.

\bibitem{LischkeEtAl2020}
A. Lischke, G. Pang, M. Gulian, F. Song, C. Glusa, X. Zheng, Z. Mao, W. Cai, M.M. Meerschaert, M. Ainsworth, G.E. Karniadakis, What is the fractional Laplacian? A comparative review with new results, {\it J. Comput. Phys.} {\bf404} (2020): 109009.

\bibitem{Liu2017}
Y. Liu, Strong maximum principle for multi-term time-fractional diffusion equations and its application to an inverse source problem, {\it Comput. Math. Appl.} {\bf73} (2017): 96--108.

\bibitem{Liu2016}
Y. Liu, W. Rundell, M. Yamamoto, Strong maximum principle for fractional diffusion equations and an application to an inverse source problem, {\it Fract. Calc. Appl. Anal.} {\bf19} (2016): 888--906.

\bibitem{LiuZhang2017}
Y. Liu, Z. Zhang, Reconstruction of the temporal component in the source term of a (time-fractional) diffusion equation, {\it J. Phys. A: Math. Theor.} {\bf50}(30) (2017): 305203.

\bibitem{MetzlerKlafter2000}
R. Metzler, J. Klafter, The random walk's guide to anomalous diffusion: a fractional dynamics approach, {\it Phys. Rep.} {\bf339} (2000): 1--77.

\bibitem{NochettoOtarolaSalgado2015}
R.H. Nochetto, E. Ot\'arola, A.J. Salgado, A PDE approach to fractional diffusion in general domains: a priori error analysis, {\it Found. Comput. Math.} {\bf15} (2015): 733--791.

\bibitem{RosOtonVivas2018}
X. Ros-Oton, H. Vivas, Higher-order boundary regularity estimates for nonlocal parabolic equations, {\it Calc. Var. Partial Differential Equations} {\bf57} (2018): 111.

\bibitem{Rychkov1999}
V.S. Rychkov, On restrictions and extensions of the Besov and Triebel--Lizorkin spaces with respect to Lipschitz domains, {\it J. London Math. Soc.} {\bf60} (1999): 237--257.

\bibitem{SaitohTuanYamamoto2003}
S. Saitoh, V.K. Tuan, M. Yamamoto, Convolution inequalities and applications, {\it J. Inequal. Pure Appl. Math.}, {\bf4} (2003): Article 50.

\bibitem{SakamotoYamamoto2011}
K. Sakamoto, M. Yamamoto, Initial value/boundary value problems for fractional diffusion--wave equations and applications to some inverse problems, {\it J. Math. Anal. Appl.} {\bf382} (2011): 426--447.

\bibitem{SalehiShayeganEtAl2019}
A.H. Salehi Shayegan, R.B. Tajvar, A. Ghanbari, A. Safaie, Inverse source problem in a space fractional diffusion equation from the final overdetermination, {\it Appl. Math.} {\bf64} (2019): 469--484.

\bibitem{ServadeiValdinoci2013}
R. Servadei, E. Valdinoci, Variational methods for non-local operators of elliptic type, {\it Discrete Contin. Dyn. Syst.} {\bf33} (2013): 2105--2137.

\bibitem{Stinga2019}
P.R. Stinga, User's guide to the fractional Laplacian and the method of semigroups, in {\it Handbook of Fractional Calculus with Applications} vol 2, De Gruyter, 2019, pp. 235--266.

\bibitem{StingaTorrea2010}
P.R. Stinga, J.L. Torrea, Extension problem and Harnack's inequality for some fractional operators, {\it Commun. Partial Differential Equations} {\bf35} (2010): 2092--2122.

\bibitem{Titchmarsh1926}
E.C. Titchmarsh, The zeros of certain integral functions, {\it Proc. London Math. Soc.} {\bf25} (1926): 283--302.

\bibitem{WeiZhang2013}
T. Wei, Z. Zhang, Reconstruction of a time-dependent source term in a time-fractional diffusion equation, {\it Eng. Anal. Bound. Elem.} {\bf37} (2013): 23--31.

\bibitem{WenCheng2018}
J. Wen, J.-F. Cheng, The method of fundamental solution for the inverse source problem for the space-fractional diffusion equation, {\it Inverse Probl. Sci. Eng.} {\bf26} (2018): 925--941.

\bibitem{YangFu2010}
F. Yang and C.-L. Fu, The method of simplified Tikhonov regularization for dealing with the inverse time-dependent heat source problem, {\it Comput. Math. Appl.}, {\bf60} (2010): 1228--1236.

\bibitem{YangFuLi2014}
F. Yang, C.-L. Fu, X.-X. Li, Identifying an unknown source in space-fractional diffusion equation, {\it Acta Math. Sci. Ser. B Engl. Ed.} {\bf34} (2014): 1012--1024.

\end{thebibliography}
\end{document}